\documentclass[11pt,reqno]{amsart}
\usepackage{amsmath,amssymb,amscd,mathabx}
\usepackage{microtype}
\usepackage[textsize=scriptsize]{todonotes}
\usepackage[letterpaper,textwidth=6in,textheight=8.75in,centering,
            headheight=14pt,headsep=17pt]{geometry}
\usepackage[hidelinks,bookmarksnumbered]{hyperref}
\hypersetup{pdftitle={Monopole Lefschetz numbers and the Triangulation Conjecture},
            pdfauthor={Daniel Ruberman and Nikolai Saveliev},
            pdfsubject={Homology cobordism and the triangulation conjecture}}
\newtheorem{theorem}{Theorem}[section]
\newtheorem{proposition}[theorem]{Proposition}
\newtheorem{lemma}[theorem]{Lemma}
\newtheorem{corollary}[theorem]{Corollary}
\theoremstyle{definition}
\newtheorem{remark}[theorem]{Remark}
\numberwithin{equation}{section}
\newcommand{\Z}{\mathbb Z}
\newcommand{\Q}{\mathbb Q}
\newcommand{\F}{\mathbb F_2}
\newcommand{\ThZ}{\Theta^3_{\Z}}
\newcommand{\Pin}{\mathrm{Pin}(2)}
\newcommand{\spinc}{\mathrm{spin}^c}
\newcommand{\lsw}{\lambda_{\mathrm{SW}}}
\newcommand{\HM}{\mathit{HM}}
\newcommand{\HMbar}{\overline{\HM}}
\newcommand{\HMto}{\widecheck{\HM}}
\newcommand{\HMfrom}{\widehat{\HM}}
\newcommand{\HMred}{\HM^{\mathrm{red}}}
\DeclareMathOperator{\im}{im}
\DeclareMathOperator{\coker}{coker}
\DeclareMathOperator{\Tor}{Tors}
\DeclareMathOperator{\tr}{tr}
\DeclareMathOperator{\rank}{rank}
\DeclareMathOperator{\Lef}{Lef}
\newcommand{\arxiv}[1]{\href{https://arxiv.org/abs/#1}{arXiv:#1}}

\title {Monopole Lefschetz numbers and the Triangulation Conjecture}
\author[Daniel Ruberman]{Daniel Ruberman}
\address{Department of Mathematics, MS 050\newline\indent Brandeis
University \newline\indent Waltham, MA 02454}
\email{\rm{ruberman@brandeis.edu}}
\author[Nikolai Saveliev]{Nikolai Saveliev}
\address{Department of Mathematics\newline\indent
University of Miami, PO Box 249085
\newline\indent Coral Gables, FL 33124}
\email{\rm{saveliev@math.miami.edu}}

\date{December 26, 2026}

\begin{document}
\lefthyphenmin=2
\righthyphenmin=3
\begin{abstract}
We use ordinary monopole homology to give another proof of Manolescu's theorem that the Rohlin invariant vanishes on elements of order two in the integral homology cobordism group. Two formulas for the Seiberg--Witten invariant of a homology $S^1\times S^3$ from our previous work with Tom Mrowka and Jianfeng Lin determine the parity of the Lefschetz number of any homology cobordism from a homology sphere to itself. We minimize the sum of the ranks of the maps induced by such a cobordism and by the same cobordism with its ends interchanged. The argument also gives an integer lift of the Rohlin invariant which changes sign under orientation reversal and which is different from Manolescu's lift $\beta$.
\end{abstract}
\maketitle

\section{Introduction}\label{sec:intro}

Let $\ThZ$ be the homology cobordism group of oriented integral homology $3$-spheres and $\rho: \ThZ \longrightarrow \Z/2$ the Rohlin homomorphism \cite{Roh}. The homomorphism $\rho$ splits if and only if there is an integral homology sphere $Y$ such that $\rho (Y) = 1$ and $Y$ is homology cobordant to $-Y$. The purpose of this paper is to give another proof of the following theorem of Manolescu.

\begin{theorem}[{\cite[Corollary 1.2]{Man}}]\label{thm:main}
Let $Y$ be an integral homology $3$-sphere. If there exists an integral homology cobordism from $-Y$ to $Y$, then $\rho(Y)=0$.
\end{theorem}

By the work of Galewski and Stern \cite{GS} and Matumoto \cite{Mat}, this gives the following corollary, disproving the Triangulation Conjecture in dimensions five and higher. 

\begin{corollary}[{\cite[Corollary 1.3]{Man}}]\label{cor:tri} For every $n\geq 5$ there is a closed topological $n$-manifold which admits no simplicial triangulation.
\end{corollary}

Manolescu proved Theorem~\ref{thm:main} by constructing an integer lift of $\rho$ which changes sign under orientation reversal. He used $\Pin$-equivariant Seiberg--Witten Floer homology; an approach using Morse--Bott theory can be found in F.~Lin \cite{Lin}. More recently, J.~Lin, Liu, Lu, Shi and Xu \cite[Theorem C]{LLLSX} proved that a spin rational homology sphere with nonzero Rohlin invariant has infinite order in the spin rational homology cobordism group.

Our proof uses the invariant $\lsw$ of homology $S^1 \times S^3$ defined in Mrowka, Ruberman and Saveliev \cite{MRS}. The letter $C$ will always denote a homology cobordism $Y \to Y$ from $Y$ to itself, and we denote by $X_C$ the homology $S^1\times S^3$ obtained by identifying its ends. Theorem A of \cite{MRS} says that $\lsw(X_C) = \rho(Y)\pmod 2$. Moreover, the splitting theorem of Lin, Ruberman and Saveliev \cite{LRS} states that
\begin{equation}\label{e:lrs-splitting}
\lsw(X_C)+h(Y)=-\Lef(C_*),    
\end{equation}
where {$h(Y)$ is the Fr{\o}yshov invariant of $Y$ and $\Lef(C_*)$ is the Lefschetz number of the cobordism-induced map $C_*$} on reduced monopole homology over $\Q$. In particular, for a fixed homology sphere \(Y\),  the parity \(\operatorname{Lef}(C_*) \pmod 2\) is the same for all homology cobordisms \(C:Y\to Y\), even though their closures \(X_C\) may be different.

In Section~\ref{sec:identity} we express $\Lef(C_*) \pmod 2$ as the sum of two traces. One is the trace of the map induced by $C$ on the even part of reduced monopole homology of $Y$, and the other of the map induced by $C^\dagger\colon -Y\to -Y$, which is the oriented cobordism $C$ with its ends interchanged. In both cases we first divide out the torsion subgroup of integral monopole homology and then tensor with \(\Z/2\).

In Section~\ref{sec:min} we choose a homology cobordism $C$ that minimizes the sum of the ranks of the maps induced by $C$ and $C^\dagger$. Assuming there is a homology cobordism from $-Y$ to $Y$, we construct a homology cobordism $D\colon Y\to Y$ so that $D$ and $D^\dagger$ each contain both $C$ and $C^\dagger$. Each new rank is at most the smaller of the two original ranks, so minimality forces equality. A common idempotent
power preserves the ranks and makes the traces equal. Since $h(Y)=0$, the trace identity gives $\rho(Y)=0$. This proves Theorem \ref{thm:main}. Another proof is then obtained by defining an integer lift of $\rho$ which changes sign under orientation reversal. It is of interest to note that, unlike the previous proofs of Theorem~\ref{thm:main} cited above, our proof does not require a \(\mathrm{Pin}(2)\)-equivariant Floer theory. The \(\mathrm{Pin}(2)\)-symmetry of the Seiberg--Witten equations does, however, enter indirectly through the proof in \cite[Section 9]{MRS} that \(\lambda_{\mathrm{SW}}\) reduces modulo two to the Rohlin invariant.


\medskip\noindent
\textbf{AI Statement.} Both the authors and ChatGPT (OpenAI, GPT-6.3 Astra) made substantial mathematical contributions to this project. Prompted by results from our earlier papers, ChatGPT suggested the main ideas of the proof, including the integer lift of the Rohlin invariant, and produced a preliminary draft of the paper. The authors independently verified the arguments and take full responsibility for the contents of the paper.


\section{Reduced monopole homology}\label{sec:background}

We follow \cite[Section~2.2]{LRS}. All homology spheres and homology cobordisms are smooth, oriented and integral. We suppress the unique $\spinc$ structure on $Y$ and use the coefficient ring $R=\Z$ or $\Q$, omitting $R$ for integral coefficients.

\subsection{The exact sequence}
According to \cite[Proposition~22.2.1]{KM}, the monopole homology groups of $Y$ are related by the long exact sequence 
\smallskip
\begin{equation}\label{eq:les}
 \cdots\longrightarrow\HMbar_*(Y;R)
 \xrightarrow{i_*}\HMto_*(Y;R)
 \xrightarrow{j_*}\HMfrom_*(Y;R)
 \xrightarrow{p_*}\HMbar_*(Y;R)\longrightarrow\cdots 
\end{equation}
with the maps \(i_*\) and \(j_*\) preserving the canonical mod 2 grading and the map \(p_*\) reversing it. The exactness of \eqref{eq:les} implies that the definitions of reduced monopole Floer homology in \cite[Definition~22.2.2]{KM} and \cite[Section~2.2]{LRS} agree,
\begin{equation}\label{eq:red}
  \HMred_*(Y;R)\, =\, \im j_* \,=\,\coker i_*.
\end{equation}
The module $\HMred_*(Y;R)$ is finitely generated over $R$ and supported in finitely many degrees \cite[Proposition~22.2.3 and Lemma~22.2.4]{KM}.

Write $[0]$ and $[1]$ for the even and odd summands in the mod 2 grading. It follows from \cite[Proposition~35.3.1]{KM} that $\HMbar_*(Y)\cong\Z[U,U^{-1}]$ is supported in even parity.
Therefore, $j_*$ is injective in odd parity and surjective in even parity, so we have the identifications
\smallskip
\begin{equation}\label{eq:parities}
  \HMto_{[1]}(Y;R)\; =\; \HMred_{[1]}(Y;R)\quad\text{and}\quad \HMred_{[0]}(Y;R)\;=\;\HMfrom_{[0]}(Y;R).
\end{equation}


\subsection{The Fr{\o}yshov invariant}
The action of $U$ lowers the $\Q$-grading by two and preserves the mod 2 grading. Over the rationals,  the image of $i_*$ is the tower $\Q[U,U^{-1}]/U\Q[U]$, up to a grading shift. Following \cite[Definition~2.5]{LRS}, we define the Fr{\o}yshov invariant
\[
  h(Y)=-\frac12\,\min\left\{d\;\big|\;
    i_*\colon\HMbar_d(Y;\Q)\longrightarrow\HMto_d(Y;\Q)
                   \text{ is nonzero}\right\}.
\]
Note that, for a homology sphere, the tower starts in an even integral degree \cite[Corollary~28.3.3]{KM}, so $h(Y)$ is an integer. The integer $h(Y)$ is invariant under homology cobordism and satisfies $h(-Y)=-h(Y)$; see
\cite{Fr,LRS}.

\begin{remark} 
For integral homology spheres, the mod 2 grading and the $\Q$-grading are compatible. This can be seen as follows. A boundary-stable reducible critical point has mod 2 grading zero and, by \cite[Corollary 28.3.3]{KM}, even integral $\Q$-grading. Since both gradings respect the relative integer grading, it follows that the two gradings are the same mod 2. The modified gradings for boundary-unstable reducibles in the bar complex both involve the same shift by \(-1\). This compatibility therefore extends to all three flavors of $\HM$.
\end{remark}


\section{A trace identity}\label{sec:identity}

\subsection{Cobordism maps and coefficients}\label{sec:maps}
A homology cobordism $P\colon Y_0\to Y_1$ has a unique $\spinc$ structure, which will be suppressed. It induces a map on each of the three monopole homology groups so that the diagram
\smallskip
\[
\begin{CD}
 \HMbar_*(Y_0;R) @>{i_*}>> \HMto_*(Y_0;R) @>{j_*}>> \HMfrom_*(Y_0;R) \\
 @V{\bar P_*}VV @V{\widecheck P_*}VV @V{\widehat P_*}VV \\
 \HMbar_*(Y_1;R) @>{i_*}>> \HMto_*(Y_1;R) @>{j_*}>> \HMfrom_*(Y_1;R)
\end{CD}
\]

\smallskip\noindent
commutes. Thus the map on $\coker i_*$ induced by $\widecheck P_*$ agrees under \eqref{eq:red} with the restriction of $\widehat P_*$ to $\im j_*$. In particular, the identifications \eqref{eq:parities} are natural with respect to homology cobordisms. Both the mod $2$ and rational gradings are preserved. Observe that the mod 2 grading changes by 
\[
 \iota(P)=\frac12\,\left(\chi(P)+\sigma(P)+b_1(Y_1)-b_1(Y_0)\right)=0
\]
reduced mod 2, and the rational grading by
\[
\frac14\,\left(c_1^2-\sigma(P)\right)-\iota(P)=0.
\]
We use \cite[Theorem~3.4.3 and Proposition~25.5.1]{KM} for functoriality and \cite[Proposition~25.4.3 and (28.3)]{KM} for the grading shifts. The uniqueness of the $\spinc$ structure on a composite means that the composition law has a single term. Note that, if homology orientations are left unspecified, the maps are defined up to an overall sign.

Write $\F=\Z/2$. For $a=0,1$ set
\[
L_a(Y)=\HMred_{[a]}(Y)/\Tor\quad \text{and}\quad E(Y)=L_0(Y)\otimes \F ,
\]
where $\Tor$ denotes the torsion subgroup. Let $F_{P,a}$ be the induced map on the free quotients and $T_P$ its reduction modulo two in even degree, so that
\[
F_{P,a}\colon L_a(Y_0)\longrightarrow L_a(Y_1)\quad\text{and}\quad T_P=F_{P,0}\otimes 1\colon E(Y_0)\longrightarrow E(Y_1).
\]
The maps $T_P$ compose without a sign ambiguity, and the product cobordism induces the identity.

Flatness of $\Q$ over $\Z$ implies that rationalization commutes with taking homology and with taking the image of $j_*$ in each degree. Since the reduced groups have finite grading support, we have a functorial isomorphism $L_a(Y)\otimes \Q = \HMred_{[a]}(Y;\Q)$.

For $C\colon Y\to Y$ the rational trace in parity $a$ is therefore the integer $\tr F_{C,a}$. Thus the rational Lefschetz number appearing in the splitting theorem \cite[Theorem A]{LRS} can be computed using the integral free quotients and subsequently reduced modulo two, even in the presence of \(2\)-torsion. In even parity this gives
\begin{equation}\label{eq:reduce}
    \tr T_C=\bigl(\tr F_{C,0}\bigr)\bmod 2 .
\end{equation}


\subsection{Turning a cobordism around}\label{sec:turn}
For $P\colon Y_0\to Y_1$, let
\[
    P^\dagger\colon -Y_1\longrightarrow -Y_0
\]
be the same oriented $4$-manifold with its ends interchanged. We write $-P\colon -Y_0\to -Y_1$ for the oppositely oriented $4$-manifold with the original order of its ends. Our composition convention is $PQ=P\circ Q$ so $(PQ)^\dagger=Q^\dagger P^\dagger$.

\begin{lemma}\label{lem:turn}
For every homology sphere $Y$ there is a perfect integral pairing
\begin{equation}\label{eq:pairing}
  \langle\,\cdot\,,\,\cdot\,\rangle_Y\colon
     L_0(-Y)\otimes L_1(Y)\longrightarrow\Z .
\end{equation}
For a homology cobordism $P\colon Y_0\to Y_1$, the maps $F_{P^\dagger,0}$ and $F_{P,1}$ are adjoint with respect to these pairings for compatible homology orientations. In particular, for $C\colon Y\to Y$ one has
\[
    \tr F_{C^\dagger,0} = \tr F_{C,1}\pmod 2 .
\]
\end{lemma}

\begin{proof}
By \eqref{eq:parities}, applied to $-Y$ and $Y$ respectively, we have
\[
  \HMred_{[0]}(-Y)\,=\,\HMfrom_{[0]}(-Y)\quad\text{and}\quad
  \HMred_{[1]}(Y)\,=\,\HMto_{[1]}(Y).
\]
Since \(H^1(Y;\mathbb R)=0\), we use the canonical homology orientation of \(Y\). The duality map of \cite[Lemma~22.5.8 and Corollary~22.5.10]{KM} reverses parity and gives an isomorphism
\smallskip
\[
   \widehat\omega_Y\colon\HMfrom_{[0]}(-Y)\xrightarrow{\ \cong\ }
                             \HMto^{[1]}(Y).
\]
Here $\HMto^{[1]}(Y)$ is the odd part of the cohomology of the degreewise dual of the chain complex defining $\HMto_*(Y)$.

In each absolute degree $d$ the universal coefficient theorem gives the evaluation map
\[
  \HMto^d(Y)\longrightarrow\operatorname{Hom}(\HMto_d(Y),\Z)
\]
as a surjection with kernel $\operatorname{Ext} (\HMto_{d-1}(Y),\Z)$. Since the chain groups in each degree are finitely generated free abelian groups \cite[Lemma~22.3.3]{KM}, this kernel is finite. Since the target is free, the kernel is precisely the torsion subgroup. Only finitely many degrees contribute to the two reduced groups above. We obtain an isomorphism
\[
   L_0(-Y)\xrightarrow{\ \cong\ }\operatorname{Hom}(L_1(Y),\Z)
\]
defining the pairing \eqref{eq:pairing}. On representatives, this pairing is given by $\langle [y],[j_*z]\rangle_Y=(\widehat\omega_Y y)(z)$. 

Give $P^\dagger$ the homology orientation determined by those of $P$, $Y_0$ and $Y_1$. According to  \cite[Proposition~25.5.3]{KM},
\[
\widehat\omega_{Y_0}\,(\widehat{P^\dagger})_* =\widecheck P^*\,\widehat\omega_{Y_1}.
\]
The sign exponent in that proposition vanishes since the cohomology class $u$ therein is the degree-$0$ class $1$, and $\iota(P)=0$. 

Naturality of evaluation
\cite[p.~62]{KM} and the identity $\widehat P_*j_*=j_*\widecheck P_*$ now give
\begin{equation}\label{eq:adjoint}
 \langle F_{P^\dagger,0\,} y,x\rangle_{Y_0}
   =\langle y,F_{P,1\,} x\rangle_{Y_1}
\end{equation}
for $y\in L_0(-Y_1)$ and $x\in L_1(Y_0)$.

For $C\colon Y\to Y$ the matrices in dual integral bases are transposes of each other and hence have equal integer traces. Changing the sign of either map leaves the congruence unchanged.
\end{proof}


\subsection{Closing up a cobordism}\label{sec:closure}
The splitting formula (Equation~\ref{e:lrs-splitting}) for $\lsw$ and the preceding discussion now give the following trace identity.

\begin{proposition}\label{prop:trace}
For every homology cobordism $C\colon Y\to Y$,
\begin{equation}\label{eq:trace}
  \tr T_C\,+\,\tr T_{C^\dagger}\,=\,\rho(Y)+h(Y)\quad\text{in }\;\F .
\end{equation}
The first trace is taken on $E(Y)$ and the second on $E(-Y)$.
\end{proposition}

\begin{proof}
Form $X_C$ by identifying the ends of $C$ to obtain an integral homology $S^1 \times S^3$, with $Y$ Poincar\'e dual to a generator of $H^1(X_C)$. Since $Y$ is oriented, this gives a homology orientation on $X_C$. Moreover, the positive normal of $Y$, followed by the orientation of $Y$, gives the orientation of $X_C$, so that cutting along $Y$ recovers $C$. The manifold $X_C$ is obviously spin. Either spin structure on $X_C$ restricts to the same spin structure on $Y$. By definition, $\rho(X_C)$ is the
Rohlin invariant of this spin cross-section so $\rho(X_C)=\rho(Y)$.

To recall the definition of $\lsw(X_C)$, choose a compact spin filling $V$ of $Y$ and form the periodic end manifold $V_+$ by attaching infinitely many copies of $C$ to $V$. With the conventions of \cite[Section~2.1]{LRS}, for a generic metric and perturbation $(g,\beta)$ on $X_C$,
\[
\lsw(X_C)=\#\mathcal M(X_C,g,\beta)-\operatorname{ind}_{\mathbb C}D^+_\beta(V_+) -\frac 1 8\, \operatorname{sign} V.
\]
Here the first term counts irreducible monopoles with signs. The perturbed Dirac operator on $V_+$ uses the periodic lifts of $(g,\beta)$ over the end. It follows from the mod-two theorem \cite[Theorem~A and Section~9]{MRS}  that
\begin{equation}\label{eq:mrs}
      \lsw(X_C)\,=\,\rho(X_C)\,=\,\rho(Y)\pmod 2
\end{equation}
and from the splitting theorem \cite[Theorem~A]{LRS} that
\begin{multline}\label{eq:lrs}
\qquad\lsw(X_C)+h(Y) = \\ - \Lef\bigl(C_*\colon\HMred_*(Y;\Q)\to\HMred_*(Y;\Q)\bigr)
=-\tr F_{C,0}+\tr F_{C,1}.\qquad
 \end{multline}
Combining \eqref{eq:mrs} and \eqref{eq:lrs}, we obtain
\[
\rho(Y)+h(Y) = -\tr F_{C,0}+\tr F_{C,1} = \tr F_{C,0}+\tr F_{C^\dagger,0} = \tr T_C+\tr T_{C^\dagger}\pmod 2 .
\]
The second congruence uses Lemma~\ref{lem:turn} and the last uses \eqref{eq:reduce}.
\end{proof}

\begin{remark}\label{rem:cylinder}
For the cylinder, \eqref{eq:trace} reads $\dim E(Y)+\dim E(-Y) = \rho(Y)+h(Y)\pmod 2$. If a homology cobordism $W\colon -Y\to Y$ induced an isomorphism on $E$, the dimensions would agree and we would be done, since $h(Y)=0$. In Section~\ref{sec:min} we use functoriality to obtain equality of ranks without assuming that $T_W$ is an isomorphism.
\end{remark}


\section{Minimizing the sum of the ranks}\label{sec:min}

\subsection{Proof of Theorem~\ref{thm:main}} In this section, we prove the main result of this paper. We begin with the following technical lemma.

\begin{lemma}\label{lem:idemp}
Given two endomorphisms of finite-dimensional vector spaces over $\F$, there is a positive integer $m$ such that the $m$-th powers of both endomorphisms are idempotent.
\end{lemma}
\begin{proof}
For a single endomorphism, this is well-known; see for instance~\cite[Section 1.2]{Howie}. To prove the lemma, apply the standard result to the direct sum of the two endomorphisms. 
\end{proof}

To prove Theorem~\ref{thm:main}, let $W\colon -Y\to Y$ be a homology cobordism. Then $h(Y)=h(-Y)=-h(Y)$, so $h(Y)=0$. Suppose $\rho(Y)=1$. By Proposition~\ref{prop:trace}, every homology cobordism $C\colon Y\to Y$ satisfies
\begin{equation}\label{eq:one}
 \tr T_C+\tr T_{C^\dagger}=1\quad\text{in }\;\F .
\end{equation}
Choose $C$ minimizing $p+q$, where $p=\rank T_C$ and $q=\rank T_{C^\dagger}$. Such a minimum exists since the product cobordism is one choice.

Both $W$ and $W^\dagger$ go from $-Y$ to $Y$. Put $S=CWC^\dagger\colon -Y\to Y$ and $D=S(-W)$. Since
$S^\dagger=CW^\dagger C^\dagger$, we obtain 
\begin{equation}\label{eq:composites}
 \begin{aligned}
 D=CWC^\dagger(-W)\colon\quad
   &\quad Y\xrightarrow{\ -W\ }-Y\xrightarrow{\ C^\dagger\ }-Y
     \xrightarrow{\ W\ }Y\xrightarrow{\ C\ }Y,\\[3pt]
 D^\dagger=(-W)^\dagger CW^\dagger C^\dagger\colon\quad
   &-Y\xrightarrow{\ C^\dagger\ }-Y\xrightarrow{\ W^\dagger\ }Y
     \xrightarrow{\ C\ }Y\xrightarrow{\ (-W)^\dagger\ }-Y .
 \end{aligned}
\end{equation}
Each composite contains both $C$ and $C^\dagger$. By functoriality, each induced map has rank at most $\min\{p,q\}$. Minimality gives
\[
p+q \;\le\; \rank T_D+\rank T_{D^\dagger} \;\le\; 2\min\{p,q\}\; \le\; p+q .
\]
Thus $p=q$. Replacing $C$ by any positive power cannot increase either rank, since $(C^m)^\dagger = (C^\dagger)^m$. Minimality therefore forces both ranks to stay fixed.

Use Lemma~\ref{lem:idemp} to choose $m>0$ so that both $T_{C^m}$ and $T_{(C^m)^\dagger}$ are idempotent. An idempotent is the identity on its image and zero on its kernel. Hence
\[
 \tr T_{C^m}+\tr T_{(C^m)^\dagger}\, =\, p+q=2p\, =\,0\pmod 2,
\]
contradicting \eqref{eq:one} applied to $C^m$.

\begin{remark} The minimum rank argument above is related to the classical fact \cite[Corollary 1.6]{Cl} that elements of minimum rank in a finite matrix semigroup form its unique minimal ideal.
\end{remark}


\subsection{An integer lift}\label{sec:lift}
We can also minimize the two ranks separately. For an arbitrary homology sphere $Y$ put
\[
    r(Y)=\min \rank T_C,
\]
where the minimum is taken over all homology cobordisms $C: Y \to Y$. This set is nonempty since it includes the product cobordism.

\begin{proposition}\label{prop:lift}
The function
\[
       b(Y)=-h(Y)-r(Y)+r(-Y)
\]
is an integer-valued homology cobordism invariant satisfying 
\[
b(-Y)=-b(Y)\quad \text{and} \quad b(Y)\,=\,\rho(Y)\pmod 2.
\]
\end{proposition}

\begin{proof}
Let $P\colon Y_0\to Y_1$ be a homology cobordism and let $Q=(-P)^\dagger\colon Y_1\to Y_0$. For every homology cobordism $C\colon Y_1\to Y_1$ we have
\[
    r(Y_0)\; \leq\; \rank(T_QT_CT_P)\; \leq\; \rank T_C .
\]
Taking the minimum over $C$ and then interchanging $Y_0$ and $Y_1$ gives $r(Y_0)=r(Y_1)$. This proves the invariance of $b$, and the identity $b(-Y)=-b(Y)$ follows from the formula.

Choose $A\colon Y\to Y$ and $B\colon -Y\to -Y$ realizing the minima $r(Y)$ and $r(-Y)$, respectively. Put $C=AB^\dagger$, so that $C^\dagger=BA^\dagger$. Since $T_C$ factors through $T_A$, its rank is at most $r(Y)$ and hence equals $r(Y)$. Similarly, $\rank T_{C^\dagger}=r(-Y)$. Both equalities persist under all positive powers, since a power cannot increase rank and is itself induced by a homology cobordism. Taking a common idempotent power as in Lemma~\ref{lem:idemp} and applying \eqref{eq:trace} gives
\[
         r(Y)+r(-Y)\, =\, \rho(Y)+h(Y)\pmod 2 .
\]
This proves the asserted congruence for $b$.
\end{proof}

Thus a homology cobordism between $Y$ and $-Y$ would force $b(Y)=0$, giving another proof of Theorem~\ref{thm:main}. The argument does not establish additivity of $b$ under connected sum.

\begin{remark}
Although the invariant $b$ shares with Manolescu's invariant $\beta$ the properties of lifting the Rohlin invariant and changing sign under orientation reversal, the two invariants are distinct. In fact, their difference is unbounded. To see this, consider the Brieskorn homology spheres \(Y_p=\Sigma(p,2p-1,2p+1)\), where $p\geq 3$ is odd. By Stoffregen~\cite[Theorem~1.8 and its proof]{Sto}, we have $\beta(Y_p)=0$ and $d(Y_p)=p-1$, hence $h(Y_p)=-(p-1)/2$. Since the reduced monopole homology of $Y_p$ is supported in odd degrees, $r(Y_p)=0$ and therefore \( b(Y_p)=(p-1)/{2}+r(-Y_p)\geq (p-1)/2.\)
\end{remark}

\end{document}